\documentclass[oneside,reqno]{amsart}
\usepackage{Macros}

\title[Contractivity of $W_2$ proximal operators]{Contractivity of Wasserstein proximal operators\\ under convexity along generalized geodesics}

\author{Sofiane Cherf, Fanch Coudreuse, Sara Farinelli, Simone Di Marino,\\ Emanuele Naldi, and Filippo Santambrogio}

\address{\textbf{SC, FS}: Universit\'e Lyon 1, Ecole Centrale de Lyon, INSA Lyon, Universit\'e Jean Monnet, CNRS, ICJ, UMR 5208, Villeurbanne, France; \textbf{SDM, SF, EN}: Dipartimento di Matematica, Universit\`a degli Studi
di Genova, Via Dodecaneso 35, 16146 Genova, Italy\\
\textbf{FC}: Bocconi University, Department of Decision Sciences and BIDSA, via R\"ontgen 1, 20136 Milano, Italy}
\email{\sloppy cherf@math.univ-lyon1.fr, fanch.coudreuse@unibocconi.it, simone.dimarino@unige.it,
sara.farinelli@edu.unige.it, emanuele.naldi@edu.unige.it, santambrogio@math.univ-lyon1.fr}

\begin{document}

\begin{abstract} 
We prove that convexity along generalized geodesics suffices for proximal operators in the quadratic Wasserstein space to be non-expansive.  More generally,  for a $\Lambda$-convex energy with $1+\Lambda>0$, the Wasserstein proximal operator is $(1+\Lambda)^{-1}$-Lipschitz continuous, this bound being sharp, and  the same bound even controls the linearized Wasserstein distance between the two proximal outputs, with either input measure as base, which is stronger. The theorem
yields non-expansivity of Wasserstein projections under the corresponding convexity hypothesis, and non-expansivity of each step of the Jordan-Kinderlehrer-Otto scheme for functional convex along generalized geodesics. The estimate has important implications for minimizing-movement approximations of gradient flows and the stability of proximal splitting methods in Wasserstein space, and simplifies many existing results.
\end{abstract}
\maketitle

\section{Introduction}

In a Hilbert space, the proximal operator of a proper, lower semicontinuous convex functional is nonexpansive. Nonexpansivity of proximal operators, also called resolvents, plays a central role both in the construction of nonlinear contraction semigroups by implicit time discretization \cite{CrandallLiggett1971} and in the convergence analysis of proximal splitting algorithms \cite{BauschkeCombettes2017}. We study the corresponding stability property in the quadratic Wasserstein space $\cl{P}_2(\bb{R}^d)$. With the time step absorbed into the energy, the Wasserstein proximal operator is given by
\[
    \Prox_{\cl{F}}[\mu] := \argmin_{\rho\in\cl{P}_2(\bb{R}^d)} \left\{\cl{F}[\rho]+\frac12 W_2^2(\rho,\mu)\right\}.
\]
Taking $\cl F=\tau\widetilde{\cl F}$ gives one step of the celebrated Jordan-Kinderlehrer-Otto scheme (referred to as JKO scheme)  for the energy $\widetilde{\cl F}$ with time step $\tau>0$~\cite{JKO,AGS08}. In dimension one, nonexpansivity follows from the isometric representation of $\cl{P}_2(\bb{R})$ as a closed convex subset of $L^2(0,1)$ via quantile functions. In higher dimensions, we study the stability of the proximal operator under convexity along generalized geodesics, a standard hypothesis in the theory of Wasserstein gradient flows~\cite[Section~9.2]{AGS08}.

Ambrosio, Gigli and Savar\'e~\cite[Remark~4.0.5(c)]{AGS08} observed that contractivity of a metric gradient flow need not carry over to its resolvent. Craig~\cite{Craig2016} explicitly identified contractivity of a single Wasserstein proximal step as an open question. For the projection onto densities bounded above by one, the question was posed by De Philippis, M\'esz\'aros, Santambrogio and Velichkov~\cite[Remark~5.1]{DePhilippis2016} and studied by Adve and M\'esz\'aros~\cite{adve2020nonexpansiveness}. The general question also arose in \cite{adve2020nonexpansiveness} and in the analysis of inexact JKO schemes~\cite{DiNaVi}. Notice that contraction in Wasserstein metric is not the only possibility, see for instance the works \cite{jacobs_l1-contraction_2021,leger_synthetic_2025} concerning $L^1$-contractivity results.

We prove that convexity along generalized geodesics implies nonexpansivity of the Wasserstein proximal operator. More generally, let $\cl F$ be proper and $\Lambda$-convex along generalized geodesics, with $\Lambda>-1$. For inputs $\mu_0,\mu_1$ as in Theorem~\ref{thm: non_expensiveness}, the proximal outputs $\rho_i=\Prox_{\cl F}[\mu_i]$ satisfy the sharper estimate
\[
    \max_{i\in\{0,1\}} W_{\mu_i}(\rho_0,\rho_1)
    \leq \frac{1}{1+\Lambda}\,W_2(\mu_0,\mu_1),
\]
where $W_{\mu_i}$ denotes the linearized Wasserstein distance based at $\mu_i$. Since $W_2(\rho_0,\rho_1)\leq W_{\mu_i}(\rho_0,\rho_1)$, this yields the same Lipschitz bound in $W_2$. Moreover, whenever $\mu_i\ll\cl{L}^d$, the estimate directly compares the optimal transport maps from $\mu_i$ to the two proximal outputs:
\[
    \bigl\|T^{\mu_i\to\rho_0}-T^{\mu_i\to\rho_1}\bigr\|_{L^2(\mu_i)}
    \leq \frac{1}{1+\Lambda}\,W_2(\mu_0,\mu_1).
\]
The case $\Lambda=0$ gives nonexpansivity. For a JKO step $\Prox_{\tau \tilde{\cl F}}$, if $\tilde{\cl F}$ is $\lambda$-convex along generalized geodesics, then taking $\Lambda=\tau\lambda$ gives the Lipschitz constant $(1+\tau\lambda)^{-1}$ whenever $1+\tau\lambda>0$.

\textbf{Consequences and relation to earlier work.}
Under convexity along generalized geodesics, earlier discrete contraction estimates controlled $W_2^2$ together with additional terms involving the energy~\cite[Lemma~4.2.4]{AGS08} or its metric slope~\cite[Theorem~1.3]{CarlenCraig2013}. For the Wasserstein projection onto densities bounded above by one, Roudneff-Chupin~\cite[Proposition~2.3.4]{RoudneffChupin2011} proved a $1/2$-H\"older estimate on bounded convex domains. De Philippis, M\'esz\'aros, Santambrogio and Velichkov~\cite[Corollary~5.3]{DePhilippis2016} extended the local $1/2$-H\"older estimate to unbounded convex domains. Di Marino, Farinelli and Naldi~\cite[Theorem~4.3]{DiFaNa} proved local $1/2$-H\"older continuity of the proximal operator for functionals $\lambda$-convex along outer generalized geodesics, with a similar result to \cite[Proposition~6(3)]{sarrazin2022} for the case $\lambda=0$. Our theorem strengthens the general H\"older estimate to global nonexpansivity and recovers several previously known cases. For totally convex functionals (a notion introduced in  \cite{CSS_2023} and in \cite{Parker2024} under a different name, see also \cite{PinSav}), the estimate follows from the Lagrangian representation of Cavagnari, Savar\'e and Sodini~\cite[Proposition~5.4(1)]{CSS_2023}; see also \cite[Proposition 2.1]{DiFaNa}. Three authors of the present paper also introduced in \cite{DiFaNa} the notion of convexity along two-base generalized geodesics, and proved in~\cite[Theorem~3.17]{DiFaNa} that in this case there is also contractivity. 

For a class of internal energies that includes the Boltzmann entropy and porous medium energies, Han and Zhu~\cite[Theorem~1.4]{HanZhu2026} very recently proved that McCann's displacement convexity condition is equivalent to $W_2$-nonexpansivity of the JKO step for every $\tau>0$. Their proof of sufficiency uses a second-variation formula (strongly related to some computations used in \cite{LetMan}) to bound the Wasserstein speed of a smooth curve of proximal outputs by that of the corresponding inputs~\cite[Proposition~7.3]{HanZhu2026}. Our theorem recovers this implication and strengthens the estimate by controlling the linearized Wasserstein distance between the outputs. In Section~\ref{sec:differential}, we explain how, in the smooth setting, convexity along generalized geodesics gives the nonnegativity of the second variation along the vector fields entering this comparison. By letting the exponent in the porous medium energy tend to infinity, Han and Zhu~\cite[Section~1.6]{HanZhu2026} also deduced $W_2$-nonexpansivity of the projection onto densities bounded above by one. Our result applies more generally to the Wasserstein projection onto any nonempty $W_2$-closed set $K$ convex along generalized geodesics, by taking $\cl F$ to be the indicator of $K$.

The estimate also applies directly to the stability analysis of Wasserstein proximal splitting methods, including the alternating proximal scheme of Cl\'ement and Maas~\cite{ClementMaas2011}, the cyclic proximal point algorithm of B\"erd\"ellima and Steidl~\cite{BerdellimaSteidl2025}, and the Wasserstein proximal-gradient method of Salim, Korba and Luise~\cite{SalimKorbaLuise2020}, as well as to the inexact JKO and proximal-gradient schemes studied in~\cite{DiNaVi}. Nonexpansivity also connects these stability estimates to the convergence theorem of Naldi and Savar\'e~\cite[Theorem~6.9]{naldisavare}, which gives weak convergence of bounded orbits for nonexpansive, asymptotically regular self-maps on weakly closed sets. 

Our contraction estimate improves the best previously known upper bound on how much the proximal operator can increase distances. For instance, according to the theory in \cite{AGS08}, suitable  applications of the discrete EVI inequality on the JKO scheme (an inequality which is also crucial for our analysis) provide 
additive error of order $\sqrt{\tau}$ or (under additional regularity assumptions) of order $\tau$. Our result shows that  this error term can be completely omitted.  A striking example can be seen in the work of Baradat and Cherf~\cite{baradat_convergence_2026}, where the classical JKO scheme is compared to its entropic version \cite{Peyre2015} with regularization parameter $\epsilon=\alpha\tau$. The estimate on the distance between the two schemes was proven to be at most of the order of $\sqrt{\tau}+\sqrt{\alpha}$, but the term $\sqrt{\tau}$ is not natural, since for $\alpha=0$ the two schemes coincide. Our contraction estimate allows to remove this additive time-step error from this comparison and thereby improves the convergence rate of the entropic JKO scheme. 

Finally, for the energies covered by our theorem, the estimate also verifies the Lipschitz assumption on the exact JKO operator in the analysis of learned operators by Feng, Wang, Needell and Lai~\cite[Assumption~2]{Fe}.

\section{Preliminaries}

\subsection{Linearized Wasserstein distance and generalized geodesics}

    We recall the notation $\Pi_o(\mu,\nu)$ for the set of optimal transport plans (for the Wasserstein-$2$ distance) between two measures $\mu,\nu \in \cl{P}_2(\bb{R}^d)$. We write $\pi_i$ for the projection onto the $i$-th coordinate and for $i\neq j$ we will denote by $\pi^{i\to j}_t$ the linear interpolation between the $i$-th and $j$-th coordinate: $\pi^{i\to j}_t=(1-t)\pi_i+t\pi_j$

    \begin{definition}[Linearized Wasserstein distance] \label{def: linearized_distance}
        Let $\mu,\rho,\eta \in \cl{P}_2(\bb{R}^d)$. 
        \begin{itemize}
            \item We denote by $\Pi_o^\mu(\rho,\eta)$ the set of all multi-marginal couplings $\Gamma \in \Pi(\mu,\rho,\eta)$ such that $(\pi_1,\pi_2)_\# \Gamma \in \Pi_o(\mu,\rho)$ and $(\pi_1,\pi_3)_\# \Gamma \in \Pi_o(\mu,\eta)$.  
            \item The linearized-distance between $\rho$ and $\eta$ based at $\mu$ is defined by
            \begin{equation} \label{eq: lower_linearized_Wasserstein_distance}
                W_{\mu}^2(\rho,\eta) := \min_{\Gamma \in \Pi_o^\mu(\rho,\eta)} \left \{ \int |y-z|^2 \dd{\Gamma(x,y,z)} \right \}. 
            \end{equation}
        \end{itemize}
    \end{definition}

    \begin{remark}
        If $\mu \ll \cl{L}^d$, and if we denote by $T^{\mu \to \nu}$ the optimal transport map from $\mu$ to some measure $\nu$, then 
        \[
            W_{\mu}(\rho,\eta) = ||T^{\mu \to \rho} - T^{\mu \to \eta}||_{L^2(\mu)}.
        \]
        This justifies the term "linearized" as we are replacing the true Wasserstein distance with a Hilbertian distance on the tangent space at one point (here, $\mu$). In dimension $1$, the linearized-distance coincides with the Wasserstein distance itself. For an arbitrary base measure, it is generally not a proper distance as it may fail to satisfy the triangular inequality~\cite{NennaPass2023}.
    \end{remark}

A curve $(\mu_t)_{t\in[0,1]}$ in $\cl P_2(\bb R^d)$ is a constant-speed Wasserstein geodesic if $W_2(\mu_s,\mu_t)=|s-t|\,W_2(\mu_0,\mu_1)$ for all $s,t\in[0,1]$. Equivalently, by~\cite[Theorem~7.2.2]{AGS08}, there exists an optimal plan $\gamma_o\in\Pi_o(\mu_0,\mu_1)$ such that $\mu_t=(\pi^{1\to 2}_t)_\#\gamma_o$ for every $t\in[0,1]$. We call a set $\cl C\subset\cl P_2(\bb R^d)$ geodesically convex if any two of its elements can be joined by such a geodesic contained in $\cl C$. 

Similarly, each $\Gamma\in\Pi_o^\mu(\rho,\eta)$ induces an interpolation between $\rho$ and $\eta$, called a generalized geodesic based at $\mu$.

    \begin{definition}[Generalized geodesics] \label{def: generalized_geodesics}
        A generalized geodesic based at $\mu \in \cl{P}_2(\bb{R}^d)$ is a curve $(\rho_t)_{t\in[0,1]}$ of the form $(\pi^{2\to 3}_t)_\# \Gamma$ for some $\Gamma \in \Pi_o^\mu(\rho,\eta)$. 
    \end{definition}

    The following statement follows easily from the characterization of optimal transport plans through sub-differentials of convex functions. 

    \begin{lemma} \label{lemma: optimality_generalized_geodesic}
        Let $(\rho_t)_{t\in[0,1]}$ be a generalized geodesic associated with some $\Gamma \in \Pi^\mu_o(\rho_0,\rho_1)$. Then for all $t \in [0,1]$, the coupling $(\pi_1,\pi^{2\to 3}_t)_\# \Gamma$ is optimal for the Wasserstein distance between $\rho_t$ and $\mu$. 
    \end{lemma}

    \begin{proof}
        Let $\gamma_t := (\pi_1,(1-t) \pi_2 + t \pi_3)_\# \Gamma \in \Pi(\mu,\rho_t)$. Let $u_i$ be a Brenier potential from $\mu$ to $\rho_i$. By optimality of the marginals $(\pi_1,\pi_2)_\#\Gamma$ and $(\pi_1,\pi_3)_\#\Gamma$, we have for $\Gamma$-a.e. $(x,y,z) \in (\bb{R}^d)^3$, $y \in \partial u_0(x)$ and $z \in \partial u_1(x)$. In particular, $(1-t) y + t z \in (1-t) \partial u_0(x) + t \partial u_1(x) \subset \partial u_t(x)$ with $u_t = (1-t) u_0 + t u_1$ convex. Hence, for $\gamma_t$-a.e. $(x,y)$ we have $y \in \partial u_t(x)$, which shows the optimality of $\gamma_t$ (as a transport plan is optimal if and only if it is supported on the sub-differential of a convex function). 
    \end{proof}

\subsection{Proximal operator and convexity along generalized geodesics}

    We now introduce the main object of these notes, namely the proximal operator associated with an energy functional. To keep the exposition as general as possible, we shall impose as little regularity as possible on $\cl{F}$. 

    \begin{definition}[Proximal operator] \label{def: proximal_operator}
        Let $\cl{F} : \cl{P}_2(\bb{R}^d) \to \bb{R} \cup \{+\infty \}$ be proper. We define the proximal operator of $\cl{F}$ at $\mu \in \cl{P}_2(\bb{R}^d)$ as the possibly empty set
        \begin{equation} \label{eq: proximal_operator}
            \Prox_\cl{F}[\mu] := \argmin_{\rho \in \cl{P}_2(\bb{R}^d)} \left \{ \cl{F}[\rho] + \frac{1}{2} W_2^2(\rho,\mu) \right \}.
        \end{equation}
        We shall denote its domain, the set where it is non-empty, by $\Dom(\Prox_\cl{F})$. When the minimizer is unique, we also write $\Prox_{\cl F}[\mu]$ for the minimizer itself.
    \end{definition}

Notice that we are not requiring $\cl F$ to be lower semicontinuous in any sense. Under suitable conditions on the growth of $\cl F$, its lower semicontinuity for the $W_2$ convergence, or for the weak-* convergence of probability measures coupled with bounds on the second moment, the existence of a minimizer above can easily be proven, which makes the set $\Prox_{\cl F}[\mu]$ non-empty. Lower semicontinuity would also allow to establish many of the proofs of this paper by approximation, but for the sake of generality we will avoid doing so.

We will focus on energy functionals satisfying a notion of convexity adapted to generalized geodesics. We write $\Dom(\cl F):=\{\rho\in\cl P_2(\bb R^d):\cl F[\rho]<+\infty\}$ for the effective domain of $\cl F$.

    \begin{definition}[Convexity along generalized geodesics with bases in $\cl C$]\label{def: convexity_generalized_geodesic} 
    Let $\cl C\subset\cl P_2(\bb R^d)$ and $\Lambda\in\bb R$. We say that $\cl F$ is $\Lambda$-convex along generalized geodesics with bases in $\cl C$ if, for every $\mu\in\cl C$ and every $\rho_0,\rho_1\in\Dom(\cl F)$, there exists $\Gamma\in\Pi_o^\mu(\rho_0,\rho_1)$ such that the associated generalized geodesic satisfies, for every $t\in(0,1)$, \begin{equation}\label{eq: convexity_generalized_geodesics} \cl F[\rho_t] \leq (1-t)\cl F[\rho_0]+t\cl F[\rho_1] -\frac{\Lambda}{2}t(1-t)\int |y-z|^2\,\dd{\Gamma(x,y,z)}. \end{equation}\end{definition} 

 In the literature, two main notions of convexity along generalized geodesics can be distinguished, depending on how large the set of base measures is. In ~\cite[Definition~9.2.4]{AGS08}, the base measures are taken in the domain of the functional. This notion corresponds in the terminology of \cite{DiFaNa} to convexity along inner generalized geodesics and can be recovered with the choice $\cl C=\Dom(\cl F)$ in the above definition. On the other hand, convexity along outer generalized geodesics, considered in \cite{CarlenCraig2013,SalimKorbaLuise2020,DiNaVi} requires convexity along generalized geodesics with arbitrary base measures in $\cl P_2(\bb R^d)$ and is recovered by choosing $\cl C=\cl P_2(\bb R^d)$.

For the readers looking for interesting examples of functionals which are convex along generalized geodesics with bases in a non-trivial subset $\cl C$, we suggest the following example: fix $N>1$ and take $\cl F$ to be the indicator function of the set of empirical measures, i.e. measures of the form $\frac1N \sum_{i=1}^N\delta_{x_i}$. This functional is convex along generalized geodesics with bases in the same set: it suffices to match the $N$ labelled particles of the base optimally to each endpoint, while in dimension $d\geq2$, this convexity can fail for absolutely continuous bases.

\section{Proof of the main result}\label{sec:proof}

Under convexity along generalized geodesics, the proximal operator satisfies a discrete version of the EVI inequality valid for the corresponding gradient flow. We refer to \cite[Theorem 4.1.2]{AGS08} for a more general approach adapted to metric spaces, or to \cite[Section 2]{baradat_convergence_2026} for an analysis in the Wasserstein case through a useful Hilbertian interpretation. We shall use here a version which makes appearing the linearized Wasserstein distance. We shall use here a version that explicitly involves the linearized Wasserstein distance. Such a formulation was already observed by Craig in \cite[Section 2]{Craig2016} and subsequently used to establish certain convergence rate from the discrete JKO scheme to the continuous in time gradient flow. 

    \begin{proposition}[Discrete EVI inequality] \label{prop: discrete_EVI}
        Suppose that $\cl F$ is $\Lambda$-convex along generalized geodesics with bases in $\cl C$, where $\Lambda>-1$. Let $\mu\in\cl C\cap\Dom(\Prox_{\cl F})$ and $\rho\in\Prox_{\cl F}[\mu]$. Then for every $\eta\in\cl P_2(\bb R^d)$ we have
        \begin{equation} \label{eq: discrete_EVI}
            \frac{1+\Lambda}{2} W_{\mu}^2(\rho,\eta) \leq \left ( \cl{F}[\eta] + \frac{1}{2} W_2^2(\eta,\mu) \right ) - \left ( \cl{F}[\rho] + \frac{1}{2} W_2^2(\rho,\mu) \right ).
        \end{equation}
        In particular, $\Prox_{\cl F}[\mu]$ consists of a single measure.
    \end{proposition}

    \begin{proof}
        We may also assume that $\cl{F}[\eta] < +\infty$, since otherwise the inequality is immediate. Let $\Gamma \in \Pi_o^{\mu}(\rho,\eta)$ be such that $\Lambda$-convexity of $\cl{F}$ holds along the associated generalized geodesic $(\rho_t)_{t\in[0,1]}$. Then, by assumption, inequality~\ref{eq: convexity_generalized_geodesics} gives
        \[
            \cl{F}[\rho_t] \leq (1-t) \cl{F}[\rho] + t \cl{F}[\eta] - \Lambda \frac{t(1-t)}{2} \int |y-z|^2 \dd{\Gamma(x,y,z)}. 
        \]
        On the other hand, by optimality of $\rho$, 
        \[
            \cl{F}[\rho_t] \geq \cl{F}[\rho] + \frac{1}{2} W_2^2(\rho,\mu) - \frac{1}{2} W_2^2(\rho_t,\mu).
        \]
        By Lemma~\ref{lemma: optimality_generalized_geodesic}, an optimal transport plan between $\mu$ and $\rho_t$ is given by $(\pi_1,\pi^{2\to 3}_t)_\# \Gamma$, hence
        \begin{align*}
            \frac{1}{2} W_2^2(\rho,\mu) - \frac{1}{2} W_2^2(\rho_t,\mu) &= \frac{1}{2} \int |x-y|^2 \dd{\Gamma(x,y,z)} - \frac{1}{2} \int |x-(1-t) y - t z|^2 \dd{\Gamma(x,y,z)} \\
            &= \frac{t}{2} \int |x-y|^2 \dd{\Gamma(x,y,z)} - \frac{t}{2} \int |x-z|^2 \dd{\Gamma(x,y,z)} \\
            &+ \frac{t(1-t)}{2} \int |y-z|^2 \dd{\Gamma(x,y,z)} \\
            &= \frac{t}{2} W_2^2(\rho,\mu) - \frac{t}{2} W_2^2(\mu,\eta) + \frac{t(1-t)}{2} \int |y-z|^2 \dd{\Gamma(x,y,z)}. 
        \end{align*}
        Substituting this into the inequality and simplifying, we obtain
        \[
            (1+\Lambda) \frac{t(1-t)}{2} \int |y-z|^2 \dd{\Gamma(x,y,z)} \leq t \left ( \cl{F}[\eta] + \frac{1}{2} W_2^2(\eta,\mu) \right ) - t \left ( \cl{F}[\rho] + \frac{1}{2} W_2^2(\rho,\mu) \right ).
        \]
        Dividing by $t$ and letting $t\to 0$ gives~\eqref{eq: discrete_EVI}, since $W_\mu^2(\rho,\eta)\leq\int |y-z|^2\,\dd\Gamma$ and $1+\Lambda>0$. If $\eta$ is also a minimizer, the right-hand side of~\eqref{eq: discrete_EVI} vanishes, so $W_2(\rho,\eta)\leq W_\mu(\rho,\eta)=0$. This proves uniqueness.
    \end{proof}

The unexperienced reader may wonder what is the connection of the inequality \eqref{eq: discrete_EVI} with the notion of EVI for gradient flows, which is crucial in the theory of \cite{AGS08}. This can be seen more easily when considering the JKO scheme for a functional $\tilde{\cl F}$ which is $\lambda$-convex along generalized geodesics: setting $\cl F = \tau \tilde{\cl F}$ and $\Lambda=\tau\lambda$, \eqref{eq: discrete_EVI} can be re-written (after estimating $W_{\mu}^2(\rho,\eta)$ from below by $W_2^2(\rho,\eta)$) as 
$$  \frac1\tau \left(\frac{1}{2} W_2^2(\rho,\eta) -\frac{1}{2} W_2^2(\eta,\mu)\right)\leq -\frac{\lambda}{2} W_2^2(\rho,\eta) +\tilde{\cl F}[\eta] - \tilde{\cl F}[\rho] - \frac{1}{2\tau} W_2^2(\rho,\mu).$$
This, discarding the last term (which is negative), provides a discrete version of 
$$\frac{d}{dt}\left(\frac12 W_2^2(\rho_t,\eta)\right)\leq -\frac{\lambda}{2} W_2^2(\rho_t,\eta)+\tilde{\cl F}[\eta] - \tilde{\cl F}[\rho_t].$$

Moreover, observe that when $\mu$ is absolutely continuous, the fact that optimal transport plans from $\mu$ are unique and induced by maps would simplify the above proof, as well as some other proofs later on in the paper. For $\cl C = \cl P_2(\bb R^d)$, it would then be possible to generalize the same results removing the absolute continuity assumption on $\mu$ by approximation, but this would require to assume $\cl F$ to be lower semicontinuous in some sense, which we prefer not to do.

\subsection{A metric differential inequality}

The proof of the Lipschitz bound for the proximal operator relies on a differential inequality for the difference of two squared Wasserstein distances along a geodesic. We first prove three preliminary lemmas, then establish the inequality in Proposition~\ref{prop: differential_inequality}.

  \begin{lemma}[Semi-concave envelope theorem]
\label{lemma: semi_concave_envelope}
Let $f:X\times[0,1]\to\bb{R}$ be such that, for some $\Lambda\in\bb{R}$,
$f(x,\cdot)$ is $\Lambda$-concave and continuous on $[0,1]$ for every
$x\in X$. Suppose that $m(t):=\inf_{x\in X}f(x,t)$ is finite for every $t\in [0,1]$. Then $m$ is absolutely continuous on
$[0,1]$, and thus differentiable for a.e. $t$. Let $t_0\in (0,1)$ be a differentiability point of $m$ such that $\min_{x\in X}f(x,t_0)$ exists and is attained for some $x^*$. Then $t\mapsto f(x^*,t)$ is differentiable at $t=t_0$ and we have
\[
     m'(t_0)=\left.\frac{\mathrm d}{\mathrm dt}
    f(x^*,t)\right|_{t=t_0}.
\]
\end{lemma}

\begin{proof}
As an infimum of uniformly $\Lambda$-concave and continuous functions,
$m$ is $\Lambda$-concave and upper semicontinuous. Thus $t\mapsto m(t)-\frac{\Lambda}{2}t^2$ is concave and upper semicontinuous, hence continuous up to the boundary by the chord inequality. Since a continuous concave function on a compact interval is absolutely continuous, so is $m$. Fix a differentiability point $t_0\in(0,1)$ of $m$ and a minimizer $x^*$. Setting $h(t):=f(x^*,t)$, we have $h(t)\geq m(t)$ for all $t$, with equality at $t=t_0$. In particular,
\[
    h'_-(t_0)
    =\lim_{r\downarrow0}\frac{h(t_0)-h(t_0-r)}{r}
    \leq m'(t_0) \leq
    \lim_{r\downarrow0}\frac{h(t_0+r)-h(t_0)}{r}
    =h'_+(t_0).
\]
By semi-concavity of $h$, we also have $h'_+(t_0)\leq h'_-(t_0)$. Hence both one-sided derivatives coincide with $m'(t_0)$, which proves at the same time the differentiability and the equality of the derivatives.
\end{proof}
\begin{lemma}
\label{lemma: car_W2}
Let $\mu_0,\mu_1,\eta\in\mathcal{P}_2(\bb{R}^d)$ and let
$\gamma_o\in\Pi_o(\mu_0,\mu_1)$. Set $\mu_t:={(\pi_t^{1\to2})}_{\#}\gamma_o$.
Then, for every $t\in[0,1]$,
\begin{equation}
W_2^2(\mu_t,\eta)=\min_{\substack{\Gamma\in\Pi(\mu_0,\mu_1,\eta)\\
(\pi_1,\pi_2)_{\#}\Gamma=\gamma_o}}\int |(1-t)x_1+tx_2-x_3^2\,d\Gamma(x_1,x_2,x_3).
\end{equation}
Moreover, an admissible plan $\Gamma$ is a minimizer if and only if $(\pi_{t}^{1\to2},\pi_3)_{\#}\Gamma\in\Pi_o(\mu_t,\eta)$.
\end{lemma}

\begin{proof}
The inequality $\leq$ follows by observing that $(\pi_t^{1\to2}\pi_3)_{\#}\Gamma\in\Pi(\mu_t,\eta)$ for every admissible $\Gamma$. Conversely, fix $\sigma_t\in\Pi_o(\mu_t,\eta)$.
By the gluing lemma, there exists $\delta_t\in\Pi(\mu_0,\mu_1,\mu_t,\eta)$ such that $$(\pi_1,\pi_2,\pi_3)_{\#}\delta_t=(\pi_1,\pi_2\pi_t^{1\to2})_{\#}\gamma_o,\qquad(\pi_3,\pi_4)_{\#}\delta_t=\sigma_t.
$$ Setting $\Gamma:=(\pi_1,\pi_2,\pi_4)_{\#}\delta_t$, we have $\Gamma\in\Pi(\mu_0,\mu_1,\eta)$ and $(\pi_1,\pi_2)_{\#}\Gamma=\gamma_o$.
Moreover, since the first constraint on $\delta_t$ implies that  $\pi_t^{1\to2}=\pi_3$ $\delta_t$-a.e., we obtain
$$(\pi_t^{1\to2},\pi_3)_{\#}\Gamma=(\pi_t^{1\to2},\pi_4)_{\#}\delta_t
=(\pi_3,\pi_4)_{\#}\delta_t=\sigma_t.$$
Hence $\int |\pi_t^{1\to2}-\pi_3|^2\,d\Gamma=W_2^2(\mu_t,\eta)$, which proves the reverse inequality and the attainment of the minimum. The characterization of minimizers follows directly from the representation formula.
\end{proof}
\begin{lemma}[Explicit derivatives] \label{lemma:semi_concavity} Let $(\mu_t)_{t\in[0,1]}$ be a constant-speed Wasserstein geodesic from $\mu_0$ to $\mu_1$. Let $\gamma_o\in\Pi_o(\mu_0,\mu_1)$ be such that $\mu_t=(\pi^{1\to 2}_t)_\#\gamma_o$. For every $\eta\in\cl P_2(\bb R^d)$, the map $s\mapsto \frac{1}{2}W_2^2(\mu_s,\eta)$ is $W_2^2(\mu_0,\mu_1)$-semiconcave and  absolutely continuous on $[0,1]$. At every $t\in(0,1)$ at which this map is differentiable, we have
\[
    \frac{\mathrm d}{\mathrm dt}\frac12 W_2^2(\mu_t,\eta) = \int \langle x_1-x_0,\pi^{1\to 2}_t(x_0,x_1)-y\rangle\,\dd{\Gamma(x_0,x_1,y)}
\]
for every $\Gamma\in\Pi(\mu_0,\mu_1,\eta)$ such that $(\pi_1,\pi_2)_\#\Gamma=\gamma_o$ and $(\pi^{1\to 2}_t,\pi_3)_\#\Gamma\in\Pi_o(\mu_t,\eta)$.

If a functional $\cl F$ is proper and $\mu_s\in\Dom(\Prox_{\cl F})$ for every $s\in[0,1]$, then the proximal value
\begin{equation}\label{eq:Moreau_envelope}
    s\mapsto\inf_{\rho \in \cl{P}_2(\bb{R}^d)}
    \left\{\cl F[\rho]+\frac12 W_2^2(\mu_s,\rho)\right\}
\end{equation}
is $W_2^2(\mu_0,\mu_1)$- semiconcave  and absolutely continuous on $[0,1]$. At every interior differentiability point $t_0$
of this value and for every $\rho_{t_0}\in\Prox_{\cl F}[\mu_{t_0}]$, the map $t\mapsto \frac12 W_2^2(\mu_t,\rho_{t_0})$ is differentiable at $t=t_0$, and
\[
    \left.\frac{\mathrm d}{\mathrm dt} \inf_{\rho \in \cl{P}_2(\bb{R}^d)} \left\{\cl F[\rho]+\frac12 W_2^2(\mu_t,\rho)\right\}\right|_{t=t_0} = \left.\frac{\mathrm d}{\mathrm dt} \frac12 W_2^2(\mu_t,\rho_{t_0})\right|_{t=t_0}.
\]
\end{lemma}
\begin{proof} Let $\gamma_o\in\Pi_o(\mu_0,\mu_1)$ be such that $\mu_t=(\pi_t^{1\to2})_{\#}\gamma_o$, for any $t\in[0,1]$, which exists as shown in \cite[Theorem~7.2.2]{AGS08}.  By using the characterization in Lemma \ref{lemma: car_W2}, for every $t\in[0,1]$, we have
\begin{align*}
W_2^2(\mu_t,\eta)
&=\min_{\substack{\Gamma\in\Pi(\mu_0,\mu_1,\eta)\\
                  (\pi_1,\pi_2)_\#\Gamma=\gamma_o}} \int |\pi_t^{1\to2}(x_0,x_1)-y|^2\,\dd{\Gamma} \\
&=\min_{\substack{\Gamma\in\Pi(\mu_0,\mu_1,\eta)\\
                  (\pi_1,\pi_2)_\#\Gamma=\gamma_o}}\left\{\int |x_0-y|^2\,\dd{\Gamma}+2t\int\langle x_1-x_0,x_0-y\rangle\,\dd{\Gamma}
  \right\}+t^2W_2^2(\mu_0,\mu_1).
\end{align*}
Thus $t\mapsto W_2^2(\mu_t,\eta)-t^2W_2^2(\mu_0,\mu_1)$ is an infimum of affine functions and is therefore concave. 
Fix a differentiability point $t_0\in(0,1)$ of $t\mapsto W_2^2(\mu_t,\eta)$ and any admissible $\Gamma$ such that $(\pi_{t_0}^{1\to2},\pi_3)_\#\Gamma\in\Pi_o(\mu_{t_0},\eta)$. Lemma \ref{lemma: semi_concave_envelope} gives
\begin{align*}
\left.\frac{\mathrm d}{\mathrm dt}\frac12 W_2^2(\mu_t,\eta)\right|_{t=t_0}
&=\left.\frac{\mathrm d}{\mathrm dt}\frac12
  \int |\pi_t^{1\to2}(x_0,x_1)-y|^2\,\dd{\Gamma}\right|_{t=t_0} =\int\langle x_1-x_0,\pi_{t_0}^{1\to2}(x_0,x_1)-y\rangle\,\dd{\Gamma}.
\end{align*}
Finally, for every $\rho\in\Dom(\cl F)$, the function $t\mapsto\cl F[\rho]+\frac12 W_2^2(\mu_t,\rho)$ is continuous on $[0,1]$ and semiconcave with constant $W_2^2(\mu_0,\mu_1)$. The infimum over $\rho\in\Dom(\cl F)$ is finite and attained for every
$t$ by assumption so that the infimum inherits the same $W_2^2(\mu_0,\mu_1)$-semiconcavity.
Lemma \ref{lemma: semi_concave_envelope} therefore gives absolute continuity of the proximal value on $[0,1]$. Moreover, let $t_0\in(0,1)$ be a differentiability point of this value. For every $\rho_{t_0}\in\Prox_{\cl F}[\mu_{t_0}]$, the lemma also gives
\[
\left.\frac{\mathrm d}{\mathrm dt}\inf_{\rho\in\Dom(\cl F)}
  \left\{\cl F[\rho]+\frac12 W_2^2(\mu_t,\rho)\right\}
\right|_{t=t_0}
=
\left.\frac{\mathrm d}{\mathrm dt}\frac12 W_2^2(\mu_t,\rho_{t_0})\right|_{t=t_0}.
\]
The infimum may be taken also over all of $\cl P_2(\bb R^d)$, since $\cl F[\rho]=+\infty$ outside $\Dom(\cl F)$, so we conclude.
\end{proof}

\begin{proposition}\label{prop: differential_inequality}
Let $(\mu_t)_{t\in[0,1]}$ be a constant-speed Wasserstein geodesic from $\mu_0$ to $\mu_1$. For every $\rho,\eta\in\cl P_2(\bb R^d)$ and every $t\in(0,1)$ at which both $s\mapsto W_2^2(\mu_s,\rho)$ and $s\mapsto W_2^2(\mu_s,\eta)$ are differentiable, we have
\begin{equation}\label{eq: ineq_a.e}
    \dv{t}\left(\frac12 W_2^2(\mu_t,\rho) -\frac12 W_2^2(\mu_t,\eta)\right) \leq W_2(\mu_0,\mu_1)\,W_{\mu_t}(\rho,\eta).
\end{equation}
\end{proposition}
\begin{proof}
Let $\gamma_o\in\Pi_o(\mu_0,\mu_1)$ represent the given geodesic, so that $\mu_s=(\pi^{1\to 2}_s )_\#\gamma_o$, and fix a common differentiability time $t$. Choose $\Gamma_t\in\Pi_o^{\mu_t}(\rho,\eta)$ attaining $W_{\mu_t}^2(\rho,\eta)$. Gluing over $\mu_t$ gives a plan $\widehat\Gamma_t$ on the variables $(x_0,x_1,y,z)$ such that
\[
    (\pi_1,\pi_2)_\#\widehat\Gamma_t=\gamma_o, \qquad (\pi^{1\to 2}_t,\pi_3,\pi_4)_\#\widehat\Gamma_t=\Gamma_t.
\]
Its $(x_0,x_1,y)$- and $(x_0,x_1,z)$-marginals are therefore admissible lifts in Lemma~\ref{lemma:semi_concavity} for $\rho$ and $\eta$, respectively. Subtracting the two derivative formulas and applying Cauchy--Schwarz gives
\[
\begin{aligned}
    \dv{t}\left(\frac12 W_2^2(\mu_t,\rho) -\frac12 W_2^2(\mu_t,\eta)\right) &= \int \langle x_1-x_0,z-y\rangle\,\dd\widehat\Gamma_t \\
    &\leq \left(\int |x_1-x_0|^2\,\dd\gamma_o\right)^{1/2} \left(\int |z-y|^2\,\dd\Gamma_t\right)^{1/2}= W_2(\mu_0,\mu_1)\,W_{\mu_t}(\rho,\eta).\qedhere
\end{aligned}
\]
\end{proof}

\begin{remark} In order to prove Lemma \ref{lemma:semi_concavity} we could use a more general differentiation result for Wasserstein distance along absolutely continuous curves already available in the literature (for instance \cite[Theorem 3.11]{cavagnari_dissipative_2023}), however this would not be sufficient to have the differentiation result for the Moreau envelope \eqref{eq:Moreau_envelope}.

Let us instead remark that working with $\mu_0 \ll \mathcal{L}^d$, the function $t \mapsto W_2^2(\mu_t,\eta)$ is actually $C^1$ (due to the uniqueness of the optimal plan), which would simplify the proofs of this section. 
\end{remark}

\subsection{Main result}

    We now have all the ingredients to prove the Lipschitz bound for the proximal operator. 

   \begin{theorem}[Lipschitz bound for the proximal operator] \label{thm: non_expensiveness} 
   Let $\cl F$ be proper and $\Lambda$-convex along generalized geodesics with bases in $\cl C$, where $\Lambda>-1$. Assume that $\cl C\cap\Dom(\Prox_{\cl F})$ is geodesically convex. For $\mu_0,\mu_1\in\cl C\cap\Dom(\Prox_{\cl F})$ and $\rho_i=\Prox_{\cl F}[\mu_i]$, we have 
   \begin{equation}\label{eq:lipschitzprox}
       \max_{i\in\{0,1\}} W_{\mu_i}(\rho_0,\rho_1)
    \leq \frac{1}{1+\Lambda}\,W_2(\mu_0,\mu_1).
   \end{equation} 
\end{theorem}

    \begin{proof}
        Let $(\mu_t)_{t\in[0,1]}$ be a constant-speed Wasserstein geodesic from $\mu_0$ to $\mu_1$ contained in $\cl C\cap\Dom(\Prox_{\cl F})$, and set $\rho_t=\Prox_{\cl F}[\mu_t]$ for every $t$. Let $\eta \in \cl{P}_2(\bb{R}^d)$ with $\cl{F}[\eta] < +\infty$ to be chosen later on, and introduce the energy error
        \[
            \Err_t[\eta] := \left ( \cl{F}[\eta] + \frac{1}{2} W_2^2(\eta,\mu_t) \right ) - \left ( \cl{F}[\rho_t] + \frac{1}{2} W_2^2(\rho_t,\mu_t) \right ).
        \]
        Then the discrete EVI inequality~\ref{eq: discrete_EVI} gives the lower bound
        \[
            \Err_t[\eta] \geq \frac{1+\Lambda}{2} W_{\mu_t}^2(\rho_t,\eta).
        \]
        By Lemma~\ref{lemma:semi_concavity}, the proximal value is absolutely continuous on $[0,1]$. Since $\eta$ is fixed, the function $t\mapsto W_2^2(\mu_t,\eta)$ is Lipschitz on $[0,1]$, so $t\mapsto\Err_t[\eta]$ is also absolutely continuous. Fix $t\in(0,1)$ at which both the proximal value and $s\mapsto W_2^2(\mu_s,\eta)$ are differentiable. This holds for almost every $t$. Since $\rho_t=\Prox_{\cl F}[\mu_t]$, Lemma~\ref{lemma:semi_concavity} gives differentiability of $s\mapsto \frac12 W_2^2(\mu_s,\rho_t)$ at $s=t$, with derivative equal to that of the proximal value. Hence, keeping $\rho_t$ fixed in the derivative with respect to $s$, we obtain
\[ \begin{aligned}
    \frac{\mathrm d}{\mathrm dt}\Err_t[\eta] &= \left.\frac{\mathrm d}{\mathrm ds} \left(\frac12 W_2^2(\mu_s,\eta) -\frac12 W_2^2(\mu_s,\rho_t)\right)\right|_{s=t}\leq W_2(\mu_0,\mu_1)\,W_{\mu_t}(\eta,\rho_t) \leq W_2(\mu_0,\mu_1) \sqrt{\frac{2\Err_t[\eta]}{1+\Lambda}},
\end{aligned}
\]
where the first inequality follows from Proposition~\ref{prop: differential_inequality} and the second from the discrete EVI.

From this, we can easily conclude that $\sqrt{2 \Err_1[\eta]} \leq \sqrt{2 \Err_0[\eta]} + \frac{1}{\sqrt{1 + \Lambda}} W_2(\mu_0,\mu_1)$. Indeed, introduce some $\epsilon > 0$, then a.e. 
        \[
            \dv{t} \sqrt{2 \Err_t[\eta] + \epsilon} = \frac{1}{\sqrt{2 \Err_t[\eta] + \epsilon}} \dv{t} \Err_t[\eta] \leq \frac{1}{\sqrt{1 + \Lambda}} W_2(\mu_0,\mu_1) \frac{\sqrt{2 \Err_t[\eta]}}{\sqrt{2 \Err_t[\eta] + \epsilon}} \leq \frac{1}{\sqrt{1 + \Lambda}} W_2(\mu_0,\mu_1).
        \]
        Integrating from $0$ to $1$ and passing to the limit in $\epsilon \to 0$ gives the asserted inequality.

        The final step is to apply this to $\eta = \rho_0$, in which case we have $\Err_0[\rho_0] = 0$ which gives $\sqrt{2 \Err_1[\rho_0]} \leq \frac{1}{\sqrt{1 + \Lambda}} W_2(\mu_0,\mu_1)$. A final application of the EVI inequality provides $\sqrt{2 \Err_1[\rho_0]}  \geq \sqrt{(1 + \Lambda)} W_{\mu_1}(\rho_0,\rho_1)$, and we obtain 
        \begin{equation*}
            W_{\mu_1}(\rho_0,\rho_1) \leq \frac{1}{1+\Lambda} W_2(\mu_0,\mu_1).
        \end{equation*}
        Which concludes the proof by symmetry of $\mu_0,\mu_1$.
    \end{proof}

\subsection{Lower semicontinuous functions.} For lower semicontinuous functions, the statement simplifies. We make use of the two following lemmas.

\begin{lemma}\label{lem:C_overlineC}
Let $\cl F$ be $W_2$-lower semicontinuous and $\Lambda$-convex along generalized geodesics with bases in $\cl C$. Then $\cl F$ is $\Lambda$-convex along generalized geodesics with bases in $\overline{\cl C}$, being $\overline{\cl C}$ the $W_2$-closure of ${\cl C}$.
\end{lemma}

\begin{proof}
Fix $\mu\in\overline{\cl C}$ and $\rho_0,\rho_1\in\Dom(\cl F)$. Take $\mu_n\in\cl C$ converging to $\mu$ in $W_2$. For each $n$, choose $\Gamma_n\in\Pi_o^{\mu_n}(\rho_0,\rho_1)$ such that the convexity inequality holds along the associated generalized geodesic $(\rho_t^n)_{t\in[0,1]}$. The plans $\Gamma_n$ are tight since their marginals are tight. Up to a subsequence, they converge narrowly to a plan $\Gamma$ with marginals $\mu,\rho_0,\rho_1$. The convergence also holds in $W_2$, since the second moment of each plan is the sum of the second moments of its marginals. By stability of optimal plans, $\Gamma\in\Pi_o^\mu(\rho_0,\rho_1)$. Let $(\rho_t)_{t\in[0,1]}$ be the generalized geodesic associated with $\Gamma$. Since $\Gamma_n\to\Gamma$ in $W_2$, we have $\rho_t^n\to\rho_t$ in $W_2$ for every $t$, and the integrals of $|y-z|^2$ against $\Gamma_n$ converge to the corresponding integral against $\Gamma$. Thus, for every $t\in(0,1)$, lower semicontinuity of $\cl F$ gives
\[\cl F[\rho_t] \leq \liminf_{n\to\infty}\cl F[\rho_t^n] \leq (1-t)\cl F[\rho_0]+t\cl F[\rho_1] -\frac{\Lambda}{2}t(1-t) \int |y-z|^2\,\dd{\Gamma(x,y,z)}.
\]
This proves the claim.
\end{proof}

\begin{lemma}\label{lem:existence}
    Let $\cl F$ be proper, $W_2$-lower semicontinuous and $\Lambda$-convex along generalized geodesics with bases in $\{\nu\}$, where $\Lambda>-1$. Then $\Prox_{\cl F} (\nu) \neq \emptyset$.
\end{lemma}
\begin{proof} We first show that the proximal objective is bounded from below, following the argument of~\cite[proof of Theorem~2.17]{MuratoriSavare2020}. Fix any $\eta_*\in\Dom(\cl F)$ and set $a:=\cl F[\eta_*]+\frac12 W_2^2(\eta_*,\nu)$. Since the proximal objective is $W_2$-lower semicontinuous, there exists $r>0$ such that
\[
    \cl F[\rho]+\frac12 W_2^2(\rho,\nu)\ge a-1
    \qquad\text{whenever } W_2(\rho,\eta_*)<r.
\]
Given $\eta\in\Dom(\cl F)$, choose $\Gamma\in\Pi_o^\nu(\eta_*,\eta)$ such that the convexity inequality for $\cl F$ holds along the associated generalized geodesic $(\eta_t)$. Write $L^2:=\int |y-z|^2\,\dd{\Gamma(x,y,z)}$. Coupling $x$ with $(1-t)y+tz$ under $\Gamma$ and expanding the square gives
\[
    W_2^2(\eta_t,\nu) \le (1-t)W_2^2(\eta_*,\nu)+tW_2^2(\eta,\nu)-t(1-t)L^2,
\]
since the $(x,y)$- and $(x,z)$-marginals of $\Gamma$ are optimal. Adding half of this inequality to the convexity inequality for $\cl F$ yields
\begin{equation}\label{eq:inproof}
    \cl F[\eta_t]+\frac12 W_2^2(\eta_t,\nu) \le (1-t)a+t\left(\cl F[\eta]+\frac12 W_2^2(\eta,\nu)\right)-\frac{1+\Lambda}{2}t(1-t)L^2.
\end{equation}
The plan $(\pi_2,(1-t)\pi_2+t\pi_3)_\#\Gamma$ has first marginal $\eta_*$ and second marginal $\eta_t$, thus \[W_2^2(\eta_*,\eta_t) \leq \int |y-((1-t)y+tz)|^2\,\dd{\Gamma(x,y,z)} = t^2\int |y-z|^2\,\dd{\Gamma(x,y,z)} = t^2L^2.\] We may therefore take $t=(2+L/r)^{-1}$, so that $tL<r$ and $t\le 1/2$. Since $W_2(\eta_*,\eta_t)\le tL<r$, we have $\cl F[\eta_t]+\frac12 W_2^2(\eta_t,\nu)\ge a-1$. Therefore, rearranging \eqref{eq:inproof} and using $1+\Lambda>0$, we obtain
\[
    \cl F[\eta]+\frac12 W_2^2(\eta,\nu) \ge a-\frac1t+\frac{1+\Lambda}{2}(1-t)L^2 \ge a-2-\frac{L}{r}+\frac{1+\Lambda}{4}L^2\ge a-2-\frac{1}{(1+\Lambda) r^2}.
\]
The infimum $m$ of the objective is therefore finite. Let $(\eta_n)$ be a minimizing sequence with objective values $m+\varepsilon_n$, where $\varepsilon_n\to0$. Choose $\Gamma\in\Pi_o^\nu(\eta_n,\eta_k)$ along whose generalized geodesic the convexity inequality holds, and denote its midpoint by $\eta_{n,k}:=((\pi_2+\pi_3)/2)_\#\Gamma$. Since $m$ is the infimum of the proximal objective and its values at $\eta_n$ and $\eta_k$ are $m+\varepsilon_n$ and $m+\varepsilon_k$, the estimate above at $t=1/2$ gives \[ \begin{aligned} m &\leq \cl F[\eta_{n,k}]+\frac12 W_2^2(\eta_{n,k},\nu) \leq m+\frac{\varepsilon_n+\varepsilon_k}{2} -\frac{1+\Lambda}{8}\int |y-z|^2\,\dd{\Gamma(x,y,z)}. \end{aligned} \] Since $(\pi_2,\pi_3)_\#\Gamma$ couples $\eta_n$ and $\eta_k$, the integral is at least $W_2^2(\eta_n,\eta_k)$. Hence \[ \frac{1+\Lambda}{8}W_2^2(\eta_n,\eta_k) \leq \frac{\varepsilon_n+\varepsilon_k}{2}. \]
Thus $(\eta_n)$ is $W_2$-Cauchy. By completeness of $\cl P_2(\bb R^d)$ it converges in $W_2$, and by lower semicontinuity its limit attains $m$. This proves $\nu\in\Dom(\Prox_{\cl F})$.
\end{proof}

\begin{corollary}\label{cor:for_lsc}
    Let $\cl F$ be proper, $W_2$-lower semicontinuous and $\Lambda$-convex along generalized geodesics with bases in $\cl C$, where $\Lambda>-1$. Assume that either $\cl C$ or $\overline{\cl C}$ is geodesically convex. For $\mu_0,\mu_1\in\overline{\cl C}$ and $\rho_i=\Prox_{\cl F}[\mu_i]$, the estimate \eqref{eq:lipschitzprox} holds.
\end{corollary}
\begin{proof}
    Under either assumption, $\overline{\cl C}$ is geodesically convex. Indeed, if $\cl C$ is geodesically convex, this follows from \cite[Lemma~9.1.4]{AGS08} applied to the constant sequence of indicator functionals of $\cl C$, whose $W_2$-$\Gamma$-limit is the indicator functional of $\overline{\cl C}$. By Lemma \ref{lem:C_overlineC}, $\cl F$ is $\Lambda$-convex along generalized geodesics with bases in $\overline{\cl C}$. Applying Lemma \ref{lem:existence} for every $\nu \in \overline{\cl C}$ we find $\overline{\cl C} \subseteq \Dom(\Prox_{\cl F}) $, and then Theorem~\ref{thm: non_expensiveness} with $\overline{\cl C}$ as the set of bases gives the claim.
\end{proof}

\begin{corollary}\label{cor:for_inner_outer}
        Let $\cl F$ be proper, $W_2$-lower semicontinuous and $\Lambda$-convex along generalized geodesics with bases in $\Dom(\cl F)$ (respectively in $\cl P_2(\bb R^d)$), where $\Lambda>-1$. For $\mu_0,\mu_1\in\overline{\cl \Dom(\cl F)}$ (respectively in $\cl P_2(\bb R^d)$) and $\rho_i=\Prox_{\cl F}[\mu_i]$, the estimate \eqref{eq:lipschitzprox} holds.
\end{corollary}
\begin{proof}
    In the case $\cl C=\Dom(\cl F)$, taking the first endpoint as base yields a Wasserstein geodesic in $\Dom(\cl F)$ between any two of its elements. In the case $\cl C=\cl P_2(\bb R^d)$, the geodesic assumption is automatic.
\end{proof}

For a nonempty $W_2$-closed set $K\subset\cl P_2(\bb R^d)$, the Wasserstein projection onto $K$ is the proximal operator of its indicator functional $\iota_K$, defined by $\iota_K(\mu)=0$ for $\mu\in K$ and $\iota_K(\mu)=+\infty$ otherwise. $K$ is said to be convex along generalized geodesics with bases in $\cl C$ if $\iota_K$ satisfies Definition \ref{def: convexity_generalized_geodesic}. If $\overline{\cl C}$ is geodesically convex, Corollary~\ref{cor:for_lsc} therefore gives a single-valued, nonexpansive projection from $\overline{\cl C}$ onto $K$ satisfying~\eqref{eq:lipschitzprox} with $\Lambda=0$. In particular, the following holds.

\begin{corollary}[Nonexpansivity of the Wasserstein projection]
Let $ K\subset\mathcal P_2(\mathbb{R}^d)$ be a nonempty
$W_2$-closed set convex along generalized geodesics with base in $\mathcal P_2(\mathbb{R}^d)$. Then the Wasserstein projection $P_{ K}$ onto $K$ is single-valued and for every $\mu_0,\mu_1\in\mathcal P_2(\mathbb{R}^d)$ it holds
\begin{align*}W_2(P_{ K}(\mu_0),P_{ K}(\mu_1))\leq W_2(\mu_0,\mu_1)
\end{align*}
\end{corollary}
This applies in particular to the set of probability measures supported on a convex set $\Omega\subseteq \mathbb{R}^d$ with densities bounded above by $M$, i.e., the set $ K_M:=\left\{\rho\mathcal{L}^d\in\mathcal P_2(\Omega): \rho\leq M\right\},$ for $M>0$.

\section{The differential and infinitesimal approach}\label{sec:differential}

In this section we compare and interpret our result in the language of the paper \cite{HanZhu2026} by Han and Zhu, but we first summarize their strategy, as their paper, which also includes several other results, is quite long and therefore hard to read if one is only interested in the Lipschitz behavior of Wasserstein proximal operators. The following discussion is very formal and adapted to a smooth setting, but in the setting of \cite{HanZhu2026} all the necessary regularity can be obtained by approximation. Also, some integration-by-parts are performed without caring about the boundary; the reader can restrict to the case of the torus or check that, at least for convex domains, the relevant boundary terms would have the good sign. 

The starting point is to consider a curve $t\mapsto \mu_t$ which is a geodesic in the Wasserstein space, and the corresponding output curve $\rho_t:=\Prox_{\cl F}[\mu_t]$. We use the optimal velocity field $v$ for the curve $\mu_t$, so that we have
\[
  \partial_t\mu+\diver(\mu v)=0.\]
  We then compute a velocity field for the curve $\rho_t$. By assuming that $\rho_t$ is absolutely continuous for every $t$ (which is standard when $\cl{F}$ contains an internal energy, otherwise it can be obtained by aproximation), one has the existence of an optimal transport map $T_t$ from $\rho_t$ to $\mu_t$, that we can assume to be smooth in both $x$ and $t$. Than, it is not difficult to see that the vector field
  $w_t:=(DT_t)^{-1}\bigl(v_t\circ T_t-\partial_t T_t\bigr)$
  satisfies
\[
  \partial_t\rho+\diver(\rho w)=0.
\]
Using the optimality conditions in the problem defining the proximal operator, we have $T_t(x)=x+\nabla p_t(x)$, where $p_t:=\frac{\delta \cl{F}}{\delta\rho}[\rho_t]$ is the first variation of $\cl{F}$ at $\rho_t$. Setting $A_t:=\mathrm{I}+D^2p_t$ we can then write $w=A^{-1}(v\circ T-\nabla\partial_t p).$
We then define the second variation operator $Q$ of the functional $\cl{F}$ (of course assuming suitable regularity), through the condition that for every smooth curve $t\mapsto \rho_t$ we should have
$$\partial_t \frac{\delta \cl{F}}{\delta\rho}[\rho_t]:=Q[\rho_t](\partial_t\rho).$$
This can also be defined in terms of second derivatives and in this case we have
$$\partial^2_{tt} \cl{F}(\rho_t)=Q[\rho_t](\partial_t\rho,\partial_t\rho)+ \int\frac{\delta \cl{F}}{\delta\rho}[\rho_t]\partial^2_{tt}\rho\dd x,$$
where now $Q$, which is a symmetric operator, is seen as a bilinear form. The integral in $\dd x$ should be in general a duality product in suitable functional spaces, but we present the case where all functions are smooth, which can be obtained by approximtion in the setting of \cite{HanZhu2026}.

We can then re-write $w$ as $A^{-1}(v\circ T-\nabla Q(\partial_t \rho)).$
We use now the condition $\partial_t \rho=-\diver(\rho w)$ and define the operator $N$, acting on vector fields, through
\[
  Nz:=Az-\nabla\bigl(Q(\diver(\rho z))\bigr).
\]
Then the condition on $w$ becomes simply $Nw=v\circ T$.

From now on we omit the dependence in $t$ of all the variables, and the dependence in $\rho$ of the first and second variation of $\cl{F}$, simply writing $p$ or $Q$. We first note that the operator $N$ is self-adjoint in $L^2(\rho)$ since 
$$\proxInner{z_1}{Nz_2}=\int Az_1\cdot z_2 \dd \rho+\int\diver(\rho z_1) Q(\diver(\rho z_2))\dd x,$$
and we use the symmetry of $A$ and $Q$ (note the subscript $\rho$ which denotes from now on norms and inner products in $L^2(\rho)$).
Moreover $N$, thanks to the presence of $A$, includes a part which is the identity, and if we set $M:=N-\mathrm{I}$ we have
$$M(z,z):=\proxInner{Mz}{z}=\int D^2p(z,z)d\rho+\int\diver(\rho z) Q(\diver(\rho z)).$$
The positivity of $M$ on suitable vector fields is the main inequality allowing \cite{HanZhu2026} to prove the contractivity of the Proximal operator. A non-trivial computation based on integration by parts and Bochner-type inequalities shows that we have $M(z,z)\geq 0$ for every vector field $z$ such that $Dz$ is diagonalizable with real eigenvalues at every point, whenever $\cl{F}(\rho)$ is defined explicitly as an internal energy of the form $\int f(\rho(x))dx+\int Vd\rho$. In this case the operator $Q$ is simply the multiplication times $f''(\rho)$ (while $V$ only appears in the definition of $p$, given by $f'(\rho)+V$).

Actually, the positivity of $M$ is a much more general fact, only depending on the convexity of $\cl{F}$ on suitable curves. This is observed in \cite{HanZhu2026} for geodesics but, strangely, not for generalized geodesics. More precisely, whenever one considers a curve $t\mapsto (id+t z)_\#\rho$, we have
$$\frac{d^2}{dt^2}\cl{F}(\rho_t)=M(z,z).$$
Take now a measure $\mu$ and an optimal transport map $S$ such that $S_\#\mu=\rho$, where $S(x)=x+\nabla u$ for $u$ smooth and $\mathrm{I}+D^2u$ positive definite. Then, for any smooth function $\varphi$ the curve $\rho_t:=(S+t\nabla\varphi)_\#\mu$ is a generalized geodesic (with base $\mu$) for small $|t|$, and its velocity field at $t=0$ is given by $z=\nabla\varphi\circ S^{-1}=\nabla\varphi\circ T$ (where we denote by $T$ the optimal map from $\rho$ to $\mu$). It is then important to define the set of vector fields of this form, i.e.
$$\mathcal{A}:=\{z=\nabla\varphi\circ T\}=\{z=A^{-1}\nabla\widetilde\varphi\}$$
(we ignore here above the precise choice of te functional space for $\varphi$ and $\widetilde\varphi$).

Here, for simplicity, we only use the map $T$ sending $\rho_t$ to $\mu_t$ (while generalized geodesics stemming from $\rho_t$ could also have a different base point than $\mu_t$). Note that setting $\widetilde\varphi:=\varphi\circ T$ one has $\nabla\widetilde\varphi=DT\nabla\varphi\circ T$ so that $A^{-1}\nabla\widetilde\varphi=\nabla\varphi\circ T$.

We then have the following fact which was not explicitly observed in \cite{HanZhu2026}: if $\cl{F}$ is convex along generalized geodesics then $M(z,z)\geq 0$ for every $z\in\mathcal{A}$ or, equivalently, $\proxNorm{z}^2\leq \proxInner{Nz}{z}$. On the other hand, note that for every $z\in \mathcal{A}$ the matrix $ADz$ is indeed symmetric (this uses the fact that $A$ is an Hessian matrix) and hence, using also the strict positivity of $A$, also $A^{1/2}Dz A^{-1/2}$ is symmetric, and hence diagonalizable, which allows \cite{HanZhu2026} to obtain anyway $M(z,z)\geq 0$ for every $z\in \mathcal A$ {\it provided the analysis is restricted to the explicit case of internal and potential energies} (other explicit cases, such as increasing convex functions of the entropy, are treated as well).

Note that if $\cl{F}$ was instead totally convex, then we would have $M(z,z)\geq 0$ for every $z$ and this would allow to conclude the proof of the contractivity very easily (confirming the result of \cite{DiFaNa}). We just need to use
$$\proxNorm{w}^2\leq\proxInner{Nw}{w}=\proxInner{v\circ T}{w}\leq\proxNorm{v\circ T}\proxNorm{w} ,$$
from which we deduce $\proxNorm{w}\leq \proxNorm{v\circ T}=||v||_{L^2(\mu)}, $
thus obtaining that the metric derivative of $\rho$ is bounded by the one of $\mu$. Yet, the totally convex assumption is too restrictive as it rules out all internal energies.

Then comes the clever idea to replace $w$ (which in general does not belong to $\mathcal{A}$) with another vector field. Proving the contractivity of the proximal operator would require to prove $\proxNorm{\widetilde w}\leq \proxNorm{v\circ T}$, where $\widetilde w$ is the minimal velocity of the curve $\rho$, i.e. the gradient vector field satisfying $\diver(\rho\widetilde w)=\diver(\rho w)$. The trick is to observe that we have $\widetilde w\in N(\mathcal{A})$, i.e. $\widetilde w=Nz$ for some $z\in \mathcal A$. To prove this, one takes $\widetilde w=\nabla q$ and chooses $z$ of the form $z=A^{-1}\nabla\varphi$, and $\varphi$ must solve
$$q=\varphi-Q(\diver(\rho A^{-1}\nabla\varphi)).$$
This, in the concrete case where $Q$ is the multiplication by $f''(\rho)$ (which can be assumed to be strictly positive by approximation), amounts to solving an elliptic PDE. Whenever $Q$ is a more general but positive operator it would be possible to invert it and solve the condition $-\diver(\rho A^{-1}\nabla\varphi)+Q^{-1}(\varphi)=Q^{-1}(q),$ by variational methods. Yet, for general $Q$ this could be hard (and, by the way, this raises interesting questions on the structure of $Q$ for functionals which are convex along geodesics or generalized geodesics). 

Once we have $\widetilde w=Nz$ we then use
$$\proxNorm{\widetilde w}^2=\proxInner{\widetilde w}{w}=\proxInner{Nz}{w}=\proxInner{z}{Nw}=\proxInner{z}{v\circ T}\leq \proxNorm{z}\proxNorm{v\circ T},$$
where the first inequality comes from the fact that the map $w\mapsto \tilde w$ is a projector in $L^2(\rho)$.
Then, we can conclude if we have $\proxNorm{z}\leq \proxNorm{\widetilde w} $. But this is a consequence of $\widetilde w=Nz$ and $\proxNorm{z}^2\leq \proxInner{z}{Nz}$, which itself comes from $z\in \mathcal{A}$.

This is more or less the strategy used in \cite{HanZhu2026}. Yet, our result proves a stronger statement, since we obtain contractivity when replacing the $W_2$ distance over $\rho$ with its linearized version with base $\mu$. This suggests that we could obtain the estimate choosing another $\widetilde w$. More precisely, there exists a  $\widetilde w$ such that  $\diver(\rho\widetilde w)=\diver(\rho w)$ and $\widetilde w\in \mathcal{A}$. This can be obtained, for instance, by minimizing $\int A\widetilde w\cdot \widetilde w\dd\rho$ under the divergence constraints, which provides, for the minimizer, the condition that $A\widetilde w$ is a gradient.

We then write
\[
  \proxNorm{\widetilde w}^2
  \leq \proxInner{\widetilde w}{N\widetilde w}
  =\proxInner{\widetilde w}{Nw}
   +\proxInner{\widetilde w}{N(\widetilde w-w)}.
\]
The equality of the divergences gives
\[
  N(\widetilde w-w)=A(\widetilde w-w).
\]
Consequently,
\[
  \proxInner{\widetilde w}{N(\widetilde w-w)}
  =\proxInner{A\widetilde w}{\widetilde w-w}
  =0,
\]
since $A\widetilde w=\nabla\varphi$ for some $\varphi$. It follows that we have
\[
  \proxNorm{\widetilde w}\leq \proxNorm{Nw}=\proxNorm{v\circ T}=||v||_{L^2(\mu)}.
\]

Note that all the computations above can be extended to the case where $\cl F$ is not convex along generalized geodesics, but only $\Lambda-$convex on them, in which case the key ingredient becomes $M(z,z)\geq\Lambda\proxNorm{z}^2$ and then $(1+\Lambda)\proxNorm{z}\leq \proxNorm{Nz}$ or $ (1+\Lambda)\proxNorm{\widetilde w}\leq \proxNorm{Nw}$, which allows to obtained the desired Lipchitz constant or the Prox operator.

We finish this section by observing that this new choice for $\widetilde w$ avoids the need to invert any operator ($N$ or $Q$), but does not solve a main issue in the differential approach presented above, that is the need for regularity: if for concrete internal energies it is possible to write the optimality conditions and use PDEs and inverse function theorems to justify the regularity, this seems out of reach for a general functional which is only assumed to be convex along generalized geodesics, which explains the choice of the proof of Section \ref{sec:proof}.

\bigskip

\noindent{\bf Remarks on the preparation of the paper.} This paper stems out of a collaboration of two initially independent groups (authors S.C., F.C., and F.S. on one side, S.D.M., S.F., and E.N. on the other side) both interested in the question of non-expansiveness of proximal operators in $W_2$. One group contacted the other after obtaining significant progress thanks to the help of AI, and they found out they had very similar results with complementary extensions and generalizations. While preparing a joint presentation of the results, \cite{HanZhu2026} appeared, with a very similar proof of nonexpansivity for internal energies. In this AI era where the paternity of the results and their timingness has different meaning than in the pre-2026 times, it was then decided that there was no point in trying to parallelly publish the same, and the goal became to prove non-expansivity for the full class of functionals convex along generalized geodesics and to fully understand and present the general idea in a way which should be at the same time easy and comprehensive. The authors believe that this paper meets this expectation. Note that the intuition that the key assumption for nonexpansivity is the convexity along generalized geodesics, as well as the general line of the proof (namely using as a crucial tool the discrete EVI similarly to the H\"{o}lder result in \cite{RoudneffChupin2011, sarrazin2022, DiFaNa}) are completely human; however the help of AI was still crucial as a proof assistant. \\

\noindent{\bf AI Statement.} Several proofs in this work have been obtained via an interaction between the authors and some LLM. The paper itself has been fully prepared by the authors, who have decided to understand and present in the way they find most suitable for diffusion of the results, and are fully responsible for the content of the paper.\\

\noindent{\bf Acknowledgments.} This work was supported by the European Union via the ERC AdG 101054420 EYAWKAJKOS project, and via the ERC AdG 101200514
OPTiMiSE. S.D.M. S.F. and E.N. are members of GNAMPA at INdAM and are supported by the INdAM-GNAMPA project “Geometria di spazi di misure: distanze di Wasserstein, loro varianti e applicazioni”, CUP E53C25002010001. S.D.M. and and S.F. acknowledge the support of  PRIN 202244A7YL. S.D.M. and E.N. acknowledge the financial support of the US Air Force Office of Scientific Research (FA8655-22-1-7034) and of the MUR Excellence Department Project awarded to Dipartimento di Matematica, Università di Genova, CUP D33C23001110001. 

The authors thank Giuseppe Savaré for useful discussions during the preparation of the paper, both about the proofs and the results.

\bibliographystyle{plain}
\bibliography{references}

\end{document}